\documentclass[11pt,twoside]{article}
\usepackage[margin=1.3in]{geometry}

\usepackage{latexsym,amsfonts,amsmath,amsthm,amssymb,makeidx}
\usepackage[title]{appendix}
\usepackage{CJK,CJKnumb,CJKulem,times,dsfont,ifthen,mathrsfs,latexsym,amsfonts,color}
\usepackage{amsmath,amsthm,makeidx,fontenc,amssymb,bm,graphicx,psfrag,listings, curves,extarrows}
\usepackage{cite}
\usepackage[colorlinks,citecolor=black,linkcolor=black]{hyperref}
\usepackage{cleveref} 
\usepackage{enumerate}  
\hypersetup{urlcolor=black}

\let\oldbibliography\thebibliography
\renewcommand{\thebibliography}[1]{%
\oldbibliography{#1}%
\setlength{\itemsep}{0pt}%
}

\makeindex
\newtheorem{theorem}{Theorem}[section]
\newtheorem{lemma}[theorem]{Lemma} 

\newtheorem{definition}[theorem]{Definition}
\newtheorem{example}[theorem]{Example}
\newtheorem{corollary}[theorem]{Corollary}
\newtheorem{remark}{Remark}[section]
\newtheorem{problem}{Open Problem}[section]

\newcommand{\p}{\Phi}

\newcommand{\R}{\mathbb R}

\newcommand{\bt}{\begin{theorem}}
\newcommand{\et}{\end{theorem}}
\newcommand{\bl}{\begin{lemma}}
\newcommand{\el}{\end{lemma}}
\newcommand{\bd}{\begin{definition}}
\newcommand{\ed}{\end{definition}}
\newcommand{\bc}{\begin{corollary}}
\newcommand{\ec}{\end{corollary}}
\newcommand{\bp}{\begin{proof}}
\newcommand{\ep}{\end{proof}}
\newcommand{\bx}{\begin{example}}
\newcommand{\ex}{\end{example}}
\newcommand{\bi}{\begin{exercise}}
\newcommand{\ei}{\end{exercise}}
\newcommand{\bo}{\begin{prop}}
\newcommand{\eo}{\end{prop}}
\newcommand{\br}{\begin{remark}}
\newcommand{\er}{\end{remark}}
\newcommand{\be}{\begin{equation}}
\newcommand{\ee}{\end{equation}}
\newcommand{\ba}{\begin{align}}
\newcommand{\ea}{\end{align}}
\newcommand{\bn}{\begin{enumerate}}
\newcommand{\en}{\end{enumerate}}
\newcommand{\bg}{\begin{align*}}
\newcommand{\bcs}{\begin{cases}}
\newcommand{\ecs}{\end{cases}}

\newcommand{\bean}{\begin{eqnarray*}}
\newcommand{\eean}{\end{eqnarray*}}

\newcommand{\sech}{\operatorname{sech}}

\numberwithin{equation}{section}

\begin{document} 
\title{ {\bf Delaunay solutions of the critical Yamabe system in four dimensions} }

\author{Zhijie Chen \;\;\;\;  Juncheng Wei \;\;\;\;   Hui Yang} 
\date{\today}
\maketitle

\begin{center}
\begin{minipage}{130mm}
\begin{center}{\bf Abstract}\end{center}
We study positive singular solutions of the critical Yamabe system
\[
\begin{cases}
-\Delta U=\mu_1U^3+\beta UV^2,\\
-\Delta V=\mu_2V^3+\beta VU^2 
\end{cases}
\quad \text{in }\mathbb R^4\setminus\{0\},
\]
where $\mu_1,\mu_2,\beta>0$. We address the open problem raised by Chen-Lin (Math. Ann. 2015: 501-523), asking whether every positive singular solution is synchronized. For strong coupling $\beta\geq\min\{\mu_1,\mu_2\}$, we obtain a complete classification: every positive solution, when it exists, is synchronized and reduces to a scalar Yamabe profile. For weak coupling $0<\beta<\min\{\mu_1,\mu_2\}$, we establish the existence of new types of Delaunay solutions, including non-synchronized periodic solutions, quasiperiodic solutions, and semi-Delaunay solutions. These new phenomena reveal a richer Delaunay structure than that of the scalar Yamabe equation. 

\vskip0.10in



\end{minipage}

\end{center}

\vskip0.20in

\section{Introduction}
In this paper, we study the critical Yamabe system in four dimensions 
\be\label{eq001}
\begin{cases}
\begin{aligned}-\Delta U & = \mu_1 U^{3} + \beta U V^{2}\\
-\Delta V & =\mu_2 V^{3} + \beta V U^{2}\\
\end{aligned}  \qquad   \text{in $\mathbb R^4 \setminus\{0\}$},\\
U, V> 0 \quad\hbox{and}\quad
U, V \in C^2(\mathbb R^4 \setminus\{0\}),
\end{cases}\ee
where $\mu_1,\mu_2$ and $\beta$ are all positive constants. The cubic nonlinearities have critical Sobolev growth in dimension four. Our aim is to understand its positive singular solutions and, in particular, the Delaunay structures created by the interaction of its two components. Geometrically, a positive solution $(U,V)$ of \eqref{eq001} defines two conformally flat metrics $g_U=U^2g_{\mathrm E}$ and $g_V=V^2g_{\mathrm E}$ on $\mathbb R^4\setminus\{0\}$, where $g_{\mathrm E}$ is the Euclidean metric. The conformal scalar curvature formula gives
\[
\begin{aligned}
R_{g_U}&=-6U^{-3}\Delta U
=6\left(\mu_1+\beta\frac{V^2}{U^2}\right),\\
R_{g_V}&=-6V^{-3}\Delta V
=6\left(\mu_2+\beta\frac{U^2}{V^2}\right).
\end{aligned}
\]
Thus $(U,V)$ determines a pair of positive scalar-curvature metrics coupled through the ratio $U/V$. Since $\beta>0$, synchronization, namely $U/V\equiv c>0$, is equivalent to $g_U=c^2g_V$ and to both scalar curvatures being constant. Non-synchronized solutions therefore give conformal metrics that are not constant multiples of one another and whose positive scalar curvatures are nonconstant.
Chen and Lin \cite{CL} studied isolated singularities of the critical elliptic system \eqref{eq001} and raised an open classification problem: 
{\it is every positive solution with both components singular at the origin necessarily of the form $(U,V)=(c_1W, c_2W)$, where $c_1,c_2>0$ and $W$ is a scalar singular Yamabe solution?} Equivalently, is the component ratio necessarily constant? Recall the scalar singular Yamabe equation  
\be\label{eq002}
\begin{cases}
-\Delta W = W^{3} \qquad \text{in $\mathbb R^4\setminus\{0\}$}, \\ 
W >0 \quad \hbox{and}\quad W \in C^2(\mathbb R^4 \setminus\{0\}). 
\end{cases}
\ee
Caffarelli, Gidas and Spruck \cite{CGS} proved that every positive solution of \eqref{eq002} with a nonremovable singularity is radially symmetric about the origin. Writing $r=|X|$, the Emden--Fowler substitution $U(X)=r^{-1}w(\ln r)$ reduces the radial equation to
\be\label{eq0023}
-w''+w=w^3 \quad \text{in }\R.
\ee
Its positive entire solutions are the constant $1$, the translates of the homoclinic profile $\sqrt{2}\,\sech x$, and the nonconstant periodic solutions, uniquely determined up to translation by their minimum in $(0,1)$. The homoclinic profile corresponds to a removable singularity. The periodic profiles give the classical Delaunay solutions, with the constant profile as the cylindrical limit.


For the Yamabe system \eqref{eq001}, Chen and Lin \cite{CL} proved that every positive solution $(U,V)$ of \eqref{eq001} with a nonremovable singularity is radially symmetric about the origin. Setting $r=|X|$ and $x=\ln r\in\R$, we introduce
the Emden--Fowler profiles $u,v$ by
\[
u(x)= r U(r), \qquad v(x)= r V(r).
\]
Then $(u,v)$ satisfies
\begin{equation}\label{equ:1}
\begin{cases}
\begin{aligned}
-u''+u&=\mu_1u^3+\beta uv^2 \\[1mm]
-v''+v&=\mu_2v^3+\beta vu^2 \\ 
\end{aligned} \qquad x \in \R, \\
u, v> 0 \quad\hbox{and}\quad u, v \in C^2(\mathbb R). 
\end{cases}
\end{equation}
This system is also a one-dimensional coupled cubic Schr\"odinger system, which arises in nonlinear optics \cite{Manakov} and in models of binary Bose--Einstein condensates \cite{HoShenoy}. In optics, the coupling term describes the phase shift induced in one polarization component by the intensity of the other. In a binary condensate, it represents the interaction between the two atomic species, through which the density of one species contributes to the effective potential experienced by the other. Over the past two decades, the existence, multiplicity, phase separation, and uniform estimates of solutions to coupled Schr\"{o}dinger systems have been extensively studied; see, e.g., \cite{AmbCol,BLWZ,CMP,ChenZou,DWW,LinWei,LiuWang,MaiaMP,NTTV,PengWang,PPVV,PS,PT,Sirakov,SZ,TerraciniVerzini,WeiWeth,WeiWu,ZhangZhang} and the references therein. In one dimension, Wei and Yao \cite{WeiYao} classified the $H^1$ solutions of \eqref{equ:1} for $\beta>0$. For the system with equal cubic interaction coefficients, Frank, Gontier and Lewin \cite{FGL} classified the real two-component $H^1$ solutions with negative spectral parameters and $\|u_1\|_{L^2}=\|u_2\|_{L^2}=1$. In the same equal-coupling setting, Guo, Luo and Wei classified the $H^1$ profiles with all components nonzero and proved nondegeneracy, first for three components \cite{GLW3} and then for $N$ components \cite{GLWN}.

The Delaunay singular solutions of \eqref{eq001} require the study of a broader class: all entire profiles of \eqref{equ:1}, without a decay assumption. Chen, Yang and Yu \cite{CYY} pointed to numerical evidence of nonperiodic positive profiles beyond homoclinic orbits, indicating the limitations of the scalar description. We call the solution $(u, v)$ synchronized if $u/v$ is constant. Throughout this paper, periodic and quasiperiodic Delaunay solutions refer to radial solutions of \eqref{eq001} whose Emden--Fowler profiles have the corresponding behavior. Our main contribution is to establish new Delaunay structures in the weakly coupled regime $0<\beta<\min\{\mu_1,\mu_2\}$. Under the respective hypotheses below, we construct non-synchronized periodic Delaunay solutions, quasiperiodic Delaunay solutions, and semi-Delaunay solutions. The first have a common period but a nonconstant component ratio; the second carry two incommensurate frequencies and are nonperiodic. We call a positive profile \textit{semi-Delaunay} if one component tends to zero at both ends of $\R$ while the other approaches phase shifts of a nonconstant positive periodic scalar profile. These three structures demonstrate how coupling goes beyond the scalar classification for \eqref{eq0023}. In the complementary range $\beta\geq\min\{\mu_1,\mu_2\}$, synchronization or nonexistence yields a complete classification.

We first state the classification and the existence of non-synchronized periodic solutions.

\begin{theorem}\label{THM01}
Let $\mu_1,\mu_2,\beta>0$. Then the following statements hold.

\begin{enumerate}
    \item [(1)] If $\beta > \max\{\mu_1,\mu_2\}$, then every solution $(u, v)$ of  \eqref{equ:1} satisfies
    \[
    \frac{u}{v}\equiv
    \sqrt{\frac{\beta-\mu_2}{\beta-\mu_1}}.
    \]
 
    \item [(2)] If  $\min\{\mu_1,\mu_2\} \leq\beta\leq \max\{\mu_1,\mu_2\}$ and $\mu_1\neq\mu_2$, then \eqref{equ:1} has no solution on $\R$. 
    
    \item [(3)] If  $0<\beta<\min\{\mu_1,\mu_2\}$ and
     \be\label{non-synch01}
    \frac{\mu_1\mu_2-\beta^2}{(\mu_1-\beta)(\mu_2-\beta)} \neq  k^2 \quad \text{for every integer } k\geq2, 
    \ee
    then \eqref{equ:1} has non-synchronized periodic solutions, that is, solutions for which $u/v$ is nonconstant.
\end{enumerate} 
\end{theorem}

When $\mu_1=\mu_2=\beta$, every solution of \eqref{equ:1} is synchronized, as shown by Caju, do \'{O} and Santos \cite{CdoS}. Together with Theorem~\ref{THM01}(1)--(2) and the scalar classification, this completes the classification for $\beta\geq\min\{\mu_1,\mu_2\}$. For $0<\beta<\min\{\mu_1,\mu_2\}$, synchronized profiles coexist with the non-synchronized periodic solutions of Theorem~\ref{THM01}(3) whenever \eqref{non-synch01} holds. These new periodic solutions bifurcate from the positive equilibrium along one of the two normal modes of the linearized system. The two oscillatory modes near this equilibrium also permit motion with two incommensurate frequencies. A fourth-order Birkhoff normal form computation identifies the twist condition needed for KAM theory. Under this condition and a Diophantine condition on the linear frequency ratio, we obtain a Cantor family of positive quasiperiodic profiles, and hence quasiperiodic Delaunay solutions of the four-dimensional system. Their nonperiodicity is a further departure from the scalar classification of \eqref{eq0023}. It also contrasts with the periodic Delaunay profiles in the scalar biharmonic and triharmonic classifications of Frank--K\"onig \cite{FK} and Andrade--Wei \cite{AW}, respectively, and in the fractional classifications of Andrade--DelaTorre--do \'{O}--Ratzkin--Wei \cite{ADdORW} and Jin--Liao--Xiong \cite{JLX}.

\begin{theorem}\label{THM:quasi-asymmetric}
Let $\mu_1,\mu_2>0$ and $0<\beta<\min\{\mu_1,\mu_2\}$. Set
\[
\sigma:=\frac{(\mu_1-\beta)(\mu_2-\beta)}{\mu_1\mu_2-\beta^2} 
\quad \text{and} \quad 
\delta:=\frac{\mu_2 - \mu_1}{\sqrt{(\mu_1-\beta)(\mu_2-\beta)}}. 
\] 
Assume that
\begin{equation}\label{eq:asymmetric-rho}
\rho_{\mu_1,\mu_2,\beta}
:=
\sqrt{\frac{\mu_1\mu_2-\beta^2}{(\mu_1-\beta)(\mu_2-\beta)}}
=
\frac{1}{\sqrt{\sigma}}
\end{equation}
is Diophantine: there exist $\gamma>0$ and $\tau>1$ such that
\begin{equation}\label{eq:asymmetric-diophantine}
|k\rho_{\mu_1,\mu_2,\beta}-l|
\geq \frac{\gamma}{|k|^\tau} 
\quad  \text{for all } l\in\mathbb Z, ~~ k\in\mathbb Z\setminus\{0\}.
\end{equation}
Assume, in addition, that
\begin{equation}\label{eq:asymmetric-nondegeneracy}
\mathcal P(\sigma,\delta)
:=
4-33\sigma-36\sigma^2-16\sigma^3
+3\delta^2(1-4\sigma)^2
\neq0.
\end{equation}
Then \eqref{equ:1} possesses a Cantor family of nonconstant, nonperiodic
quasiperiodic solutions.  
\end{theorem}

\begin{remark}
Here ``a Cantor family'' means that the solutions arise from
invariant tori indexed by a Cantor-type set of action parameters,
with $\mu_1,\mu_2$ and $\beta$ fixed. This set results from excluding
resonant and near-resonant values in the KAM construction.
\end{remark}

Set
\[
v_*=\frac{1}{\sqrt{\mu_2}} 
\quad \text{and} \quad 
U_*(x)=\sqrt{\frac{2}{\mu_1}}\,\sech x.
\]
For sufficiently small $a\ne0$, let $V_a$ denote the solution of
\begin{equation}
-V_a'' + V_a = \mu_2V_a^3,
\qquad
V_a(0)=v_*+a,
\qquad
V_a'(0)=0.
\label{eq:Va}
\end{equation}
As established below, $V_a$ is a nonconstant, positive, even periodic
solution. Denote its least positive period by $T_a$, and set
\[
m_a=\min_{x\in\R}V_a(x)>0.
\]

A third phenomenon is the existence of semi-Delaunay solutions under weak coupling. At $\beta=0$, the pair $(U_*,V_a)$ combines a homoclinic pulse with a positive periodic oscillation. For each fixed sufficiently small $a>0$, we prove that this configuration persists for all sufficiently small $\beta>0$ as a positive semi-Delaunay solution: the first component decays at both ends of $\R$, and the second approaches a translate of $V_a$ at each end, with possibly different phase shifts. Dynamically, these solutions are homoclinic to the semitrivial
periodic orbit with profile $(0,V_a)$. We construct them by a Melnikov argument that yields a transverse intersection of its
stable and unstable manifolds within the corresponding energy surface.

\begin{theorem}\label{thm:mainsemi}
Let $\mu_1,\mu_2>0$. There exists $a_0>0$ such that, for every fixed $a \in (0, a_0)$ there exists $\beta_0(a)>0$ with the following property.
For every $0<\beta<\beta_0(a)$, system \eqref{equ:1} has a solution $(u_{\beta,a},v_{\beta,a})$ satisfying the following conclusions.

\begin{enumerate}
  \item [(1)] The solution is strictly positive, and its second component is
uniformly bounded away from zero:
\begin{equation}
u_{\beta,a}(x)>0,
\quad
v_{\beta,a}(x)\ge \frac{m_a}{2}>0 
\quad  \text{for all }  x\in\R.
\label{eq:positive}
\end{equation}

  \item [(2)] There exist phases $\phi_+,\phi_-\in\R$ and constants $C,\lambda>0$
such that
\begin{align}
&|u_{\beta,a}(x)|+|u_{\beta,a}'(x)| \notag\\
&\quad
+|v_{\beta,a}(x)-V_a(x+\phi_\pm)| +|v_{\beta,a}'(x)-V_a'(x+\phi_\pm)|
\le Ce^{-\lambda|x|}
\label{eq:asymptotic}
\end{align}
for all sufficiently large positive (resp. negative) $x$.
In particular, $\lim_{|x|\to\infty}u_{\beta,a}(x)=0$.

 \item [(3)] The solutions can be translated so that $u_{\beta,a}'(0)=0$ and, with this normalization,
\begin{equation}
(u_{\beta,a},v_{\beta,a})
\to  (U_*,V_a)
\quad\text{in }C^2_{\mathrm{loc}}(\R;\R^2)
\quad\text{as }\beta\downarrow0.
\label{eq:local-convergence}
\end{equation}
\end{enumerate}
\end{theorem}

\begin{remark}[Negative coupling]\label{rem:negative-semi}
For each fixed $a\in(0,a_0)$, after decreasing $\beta_0(a)$ if necessary, all three conclusions of Theorem~\ref{thm:mainsemi} also hold for $-\beta_0(a)<\beta<0$, with $\beta\uparrow0$ in \eqref{eq:local-convergence}.
Indeed, the simple zero of the normalized splitting function $F_a$ in \eqref{eq:F-definition} continues to either side of $\beta=0$, and the hyperbolicity and exponential tail estimates persist on both sides. For $\beta<0$, the coefficient in the first equation on the tails satisfies $1-\beta v^2-\mu_1u^2\ge 1-\mu_1u^2$, so the same positivity argument applies.
\end{remark}

The constructions of scalar singular solutions with prescribed isolated singularities by Schoen \cite{Schoen88} and Mazzeo--Pacard \cite{MP99} suggest analogous questions for the coupled system. The work of Mazzeo--Pacard \cite{MP96} on singularities along submanifolds motivates a further question concerning higher-dimensional singular sets. We conclude with four open problems. The first three concern positive singular solutions of \eqref{eq001} in $\mathbb R^4\setminus\Lambda$, where $\Lambda=\{p_1,\ldots,p_k\}$ consists of distinct nonremovable singularities and $k=3$ or $4$. We require that infinity be removable after Kelvin transformation, so that $\Lambda$ is the entire singular set on the conformal compactification $\mathbb S^4$. Throughout, fix $\mu_1,\mu_2>0$ and $0<\beta<\min\{\mu_1,\mu_2\}$; for the first three problems, assume additionally that the required types of model profiles exist. 

An end at $p_j$ is said to be of a given type if it is asymptotic to a model profile $(u_j,v_j)$ of that type, in the componentwise relative sense
\[
\sup_{\theta\in\mathbb S^3}
\left(
\left|\frac{rU(p_j+r\theta)}{u_j(\ln r+\tau_j)}-1\right|
+\left|\frac{rV(p_j+r\theta)}{v_j(\ln r+\tau_j)}-1\right|
\right)\longrightarrow0
\quad\text{as }r \to 0,
\]
for some $\tau_j\in\mathbb R$. This relative formulation also specifies the leading behavior of the decaying component of a semi-Delaunay profile. 

\begin{problem}[Periodic and quasiperiodic ends]\label{prob:mixed-periodic-quasiperiodic}
For $k=3$, does there exist such a solution with a nonconstant synchronized periodic Delaunay end at $p_1$, a non-synchronized periodic Delaunay end at $p_2$, and a nonperiodic quasiperiodic Delaunay end at $p_3$?
\end{problem}

\begin{problem}[Coexistence of the three new end types]\label{prob:three-new-end-types}
For $k=3$, does there exist such a solution with a non-synchronized periodic Delaunay end at $p_1$, a nonperiodic quasiperiodic Delaunay end at $p_2$, and a semi-Delaunay end at $p_3$?
\end{problem}

\begin{problem}[Prescribed configurations with four end types]\label{prob:four-end-types}
Given four distinct points $p_1,p_2,p_3,p_4$, does there exist such a solution with a nonconstant synchronized periodic Delaunay end at $p_1$, a non-synchronized periodic Delaunay end at $p_2$, a nonperiodic quasiperiodic Delaunay end at $p_3$, and a semi-Delaunay end at $p_4$? 
\end{problem}

\begin{problem}[Higher-dimensional singular sets]\label{prob:positive-dimensional-singularities}
Given any smooth closed embedded curve $\Sigma\subset\mathbb R^4$, does there exist a positive solution $(U,V)$ of \eqref{eq001} in $\mathbb R^4\setminus\Sigma$ such that $U/V$ is nonconstant, every point of $\Sigma$ is a nonremovable singularity?  
\end{problem}

The remainder of this paper is organized as follows. Section~\ref{sec:preliminaries} records the extremum lemmas and the Lyapunov center theorem. In Section~\ref{Clas}, we classify the positive solutions for $\beta\geq\min\{\mu_1,\mu_2\}$ and construct non-synchronized periodic solutions under weak coupling and nonresonance. In Section~\ref{Quasi}, we compute the fourth-order Birkhoff normal form at the positive equilibrium and use KAM theory to obtain quasiperiodic solutions. In Section~\ref{semi-localized}, we construct semi-Delaunay solutions by showing that the stable and unstable manifolds of a periodic orbit intersect transversely on its energy surface.

\section{Preliminaries}\label{sec:preliminaries}
In this section, we first establish approximate maximum and minimum point lemmas to control the ratio $u/v$ near its supremum and infimum in the proof of Theorem~\ref{THM01}(1). We then recall the Lyapunov center theorem and derive the first-order expansion that shows the periodic solutions constructed in Theorem~\ref{THM01}(3) have nonconstant component ratio.

\begin{lemma}[Approximate Maximum Point Lemma]\label{AppMax}
Let $u\in C^{2}(\mathbb{R}^{N})$ be bounded from above, and set
\[
M:=\sup_{x\in\mathbb{R}^{N}}u(x)<+\infty.
\]
Then there exists a sequence $\{x_{n}\}\subset\mathbb{R}^{N}$ such that
\[
u(x_{n})\to M, \qquad |\nabla u(x_{n})|\to 0, 
\]
and
\[
\limsup_{n\to\infty}\Delta u(x_{n})\leq 0.
\]
\end{lemma}

\begin{proof}
Let $\{\varepsilon_n\}\subset(0,+\infty)$ be a sequence such that
$\varepsilon_n\to0$. For each $n$, define
\[
u_n(x):=u(x)-\varepsilon_n|x|^2,
\qquad x\in\mathbb{R}^{N}.
\]
Since $u$ is bounded from above, we have
\[
u_n(x)\to -\infty
\qquad\text{as }|x|\to +\infty.
\]
Consequently, $u_n$ attains its global maximum at some point
$x_n\in\mathbb{R}^{N}$. At the maximum point $x_n$, the first-order optimality condition gives
\[
\nabla u_n(x_n)=0.
\]
Hence $\nabla u(x_n)=2\varepsilon_n x_n$. We first prove that $u(x_n)\to M$. For every fixed $y\in\mathbb{R}^{N}$, the maximality of $x_n$ implies
\[
u(x_n)-\varepsilon_n|x_n|^2
\geq
u(y)-\varepsilon_n|y|^2.
\]
Taking the lower limit as $n\to\infty$, we have  $\liminf_{n\to\infty}u(x_n)\geq u(y)$. Since $y$ is arbitrary, we obtain $\liminf_{n\to\infty}u(x_n)\geq M$. This, together with the definition of $M$, yields 
\[
u(x_n)\to M.
\]
Using the maximality of $x_n$ with $y=0$, we obtain
\[
u(x_n)-\varepsilon_n|x_n|^2
\geq u(0).
\]
Therefore,
\[
\varepsilon_n|x_n|^2
\leq u(x_n)-u(0)
\leq M-u(0).
\]
Consequently,
\[
\left|\nabla u(x_n)\right|
=
2\varepsilon_n|x_n|
\leq
2\sqrt{\varepsilon_n}\,
\sqrt{M-u(0)} \to 0.
\]
By the second-order optimality condition at the maximum point
$x_n$, we have $D^{2}u_n(x_n)\leq0$ and then 
\[
D^{2}u(x_n)\leq2\varepsilon_n I_N.
\]
Taking the trace and sending $n\to\infty$ yields
\[
\limsup_{n\to\infty}\Delta u(x_n)\leq0.
\]
This proves Lemma \ref{AppMax}. 
\end{proof}

Similarly, we have the following approximate minimum point lemma.

\begin{lemma}[Approximate Minimum Point Lemma]
Let $u\in C^{2}(\mathbb{R}^{N})$ be bounded from below, and set
\[
m:=\inf_{x\in\mathbb{R}^{N}}u(x)>-\infty.
\]
Then there exists a sequence $\{x_n\}\subset\mathbb{R}^{N}$ such that
\[
u(x_n)\to m,
\qquad
|\nabla u(x_n)|\to 0,
\]
and
\[
\liminf_{n\to\infty}\Delta u(x_n)\geq 0.
\]
\end{lemma}

The following is the potential-system form of the Lyapunov center theorem (see Kielh\"{o}fer \cite{Kie}).

\begin{theorem}[Lyapunov Center Theorem]\label{thm:lyapunov-center}
Suppose that $z_0 \in \R^2 $ is an equilibrium of a smooth autonomous
second-order system
\[
z''+\nabla W(z)=0,
\]
and that the matrix $D^2W(z_0)$ is positive definite with distinct eigenvalues
$\omega_1^2,\omega_2^2$, where $\omega_1,\omega_2>0$. If
\[
m\omega_1\neq \omega_2
\qquad\text{for every integer }m\geq 2,
\]
then there exists a one-parameter family of nonconstant periodic
solutions $z_\varepsilon$ tending to $z_0$ as $\varepsilon\to0$, with periods $T_\varepsilon$ satisfying
\[
T_\varepsilon\to\frac{2\pi}{\omega_1}.
\]
\end{theorem}

For clarity, write $\Omega_\varepsilon=2\pi/T_\varepsilon$ and choose a unit eigenvector $e_1$ for $\omega_1^2$. The first-order expansion, after fixing the phase and parametrizing the branch by its first harmonic, is
\[
z_\varepsilon(\tau/\Omega_\varepsilon)
=z_0+\varepsilon e_1\cos\tau+O(\varepsilon^2)
\quad\text{in }C^2_{\mathrm{per}}([0,2\pi]).
\]
Indeed, in the even $2\pi$-periodic $C^{2,\alpha}$ space, $0<\alpha<1$, the rescaled linearization
$L=\omega_1^2\partial_\tau^2+D^2W(z_0)$ has kernel spanned by $e_1\cos\tau$ and range equal to its $L^2$-orthogonal complement in the even $C^{0,\alpha}$ space, by the cosine expansion and nonresonance.
Differentiating $\Omega^2\partial_\tau^2+D^2W(z_0)$ in $\Omega$ and applying it to the kernel vector gives $-2\omega_1e_1\cos\tau$, which lies outside this range.
The simple-eigenvalue bifurcation theorem of Crandall and Rabinowitz \cite{CR71} thus gives a periodic branch with $\Omega_\varepsilon\to\omega_1$ and tangent $e_1\cos\tau$. The smooth dependence on $\varepsilon$ in \cite{CR71} yields the stated $O(\varepsilon^2)$ remainder.

\section{Classification and non-synchronized periodic solutions}\label{Clas}
For $\beta\geq\min\{\mu_1,\mu_2\}$, we use a Wronskian identity to show that every such solution has constant ratio $u/v$. For $0<\beta<\min\{\mu_1,\mu_2\}$, we apply the Lyapunov center theorem at the positive equilibrium to construct a branch of positive periodic solutions with nonconstant ratio under the nonresonance condition in Theorem~\ref{THM01}(3). 
Set
\[
W:=u'v-uv'.
\]
\begin{lemma}\label{Wronskian}
Let $(u,v)$ be a positive bounded solution of \eqref{equ:1}. Then
$u'$, $v'$, and $W$ are bounded on $\R$, and
\begin{equation}\label{Wro01}
W'
=
uv\bigl[(\beta-\mu_1)u^2-(\beta-\mu_2)v^2\bigr].
\end{equation}
\end{lemma}

\begin{proof}
Since $u$ and $v$ are bounded, the right-hand sides of \eqref{equ:1}
are bounded. Hence $u''$ and $v''$ are bounded. Therefore $u'$ and $v'$ are bounded, and consequently $W$ is bounded. By the equation, 
\[
u''=u-\mu_1u^3-\beta uv^2,
\qquad
v''=v-\mu_2v^3-\beta u^2v.
\]
Thus
\begin{align*}
W' =u''v-uv'' =uv\bigl[(\beta-\mu_1)u^2-(\beta-\mu_2)v^2\bigr].
\end{align*}
This establishes Lemma \ref{Wronskian}. 
\end{proof}

\begin{proof}[Proof of Theorem \ref{THM01}] 
The proof is divided into three cases. 

\medskip 

\noindent\textbf{Case 1. $\beta > \max\{\mu_1,\mu_2\}$}. By Chen-Lin \cite[Theorems 1.1 and 1.2]{CL} and Chen-Yang-Yu \cite[Theorem 1.4]{CYY}, either $(u, v)$ is a homoclinic solution with $u(x) = \sqrt{\frac{2(\beta-\mu_2)}{\beta^2-\mu_1\mu_2}}\,\operatorname{sech}(x-x_0)$ and $v(x)=\sqrt{\frac{2(\beta-\mu_1)}{\beta^2-\mu_1\mu_2}}\, \operatorname{sech}(x-x_0)$, or there exists $c>0$ such that 
\[
u(x), \, v(x) \geq c \qquad \forall x \in \R. 
\] 
Thus, we only need to consider the latter case. Set
\[
r:=\frac{u}{v},
\qquad
r_*^2:=\frac{\beta-\mu_2}{\beta-\mu_1}.
\]
Since $u$ and $v$ are bounded above (see \cite[Lemma 3.2]{CL}) and below by positive constants, 
$r$ is bounded above and bounded away from zero.
A direct computation gives
\begin{equation}
(v^2r')' = W'= 
(\beta-\mu_1)rv^4(r^2-r_*^2). 
\end{equation}
Let
\[
M_r:=\sup_{\R}r.
\]
Suppose that $M_r>r_*$. By the approximate maximum point lemma,
there is a sequence $x_n$ such that
\[
r(x_n)\to M_r,\qquad
r'(x_n)\to0,\qquad
\limsup_{n\to\infty}r''(x_n)\leq0.
\]
Since $v$ is bounded above and below and $M_r>r_*$, we have 
\[
(v^2r')' (x_n) =(\beta-\mu_1)r(x_n)v(x_n)^4(r(x_n)^2-r_*^2) > c_0>0 
\]
for sufficiently large $n$. On the other hand,
\[
(v^2r')'=v^2r''+2vv'r',
\]
and $v,v'$ are bounded. Hence
\[
\limsup_{n\to\infty}(v^2r')'(x_n)\leq0,
\]
a contradiction. Thus
\begin{equation}\label{sup}
\sup_{\R}r\leq r_*. 
\end{equation}

Similarly, let
\[
m_r:=\inf_{\R}r.
\]
If $m_r<r_*$, then $m_r>0$ because $r$ is bounded away from zero.
Using the approximate minimum point lemma, we find a sequence $y_n$
such that
\[
r(y_n)\to m_r,\qquad
r'(y_n)\to0,\qquad
\liminf_{n\to\infty}r''(y_n)\geq0.
\]
Then, along the sequence $y_n$, we have
\[
(v^2r')' (y_n) =(\beta-\mu_1)r(y_n)v(y_n)^4(r(y_n)^2-r_*^2) <- c_1<0 
\]
for sufficiently large $n$, whereas
\[
\liminf_{n\to\infty}(v^2r')'(y_n)\geq0,
\]
a contradiction. Hence
\begin{equation}\label{inf}
\inf_{\R}r\geq r_*. 
\end{equation}
Combining \eqref{sup} and \eqref{inf} yields $r \equiv r_* =\sqrt{\frac{\beta-\mu_2}{\beta-\mu_1}}$. This proves the first case. 

\medskip 

\noindent\textbf{Case 2. } $\min\{\mu_1,\mu_2\} \leq\beta\leq \max\{\mu_1,\mu_2\}$ and $\mu_1\neq\mu_2$. By interchanging the roles of $u$ and $v$, we may assume
\[
\mu_1>\mu_2.
\]
Then
\[
\mu_2\leq\beta\leq\mu_1.
\]
By Chen-Lin \cite[Lemma 3.2]{CL}, $u$ and $v$ are both bounded. Using Lemma \ref{Wronskian}, we obtain 
\[
W'
=
uv\bigl[(\beta-\mu_1)u^2+(\mu_2-\beta)v^2\bigr].
\]
Both coefficients are nonpositive, and at least one is strictly
negative. Since $u,v>0$, it follows that
\[
W'(x)<0
\qquad\text{for every }x\in\R. 
\]
Since $W$ is bounded and strictly decreasing, the finite limit
\[
L_+:=\lim_{x\to+\infty}W(x)
\]
exists. We claim that $L_+=0$. If $L_+<0$, then there exist $c>0$ and
$R>0$ such that
\[
W(x)\leq-c,\qquad x\geq R.
\]
Since
\[
\left(\frac{u}{v}\right)'
=
\frac{W}{v^2},
\]
and $v$ is bounded from above, we get
\[
\left(\frac{u}{v}\right)'
\leq
-\frac{c}{\|v\|_\infty^2}, 
\qquad x\geq R.
\]
Consequently, $u/v$ becomes negative for sufficiently large $x$, a
contradiction.
If $L_+>0$, then for some $c>0$ and $R>0$,
\[
W(x)\geq c,\qquad x\geq R.
\]
Since
\[
\left(\frac{v}{u}\right)'
=
-\frac{W}{u^2},
\]
we obtain
\[
\left(\frac{v}{u}\right)'
\leq
-\frac{c}{\|u\|_\infty^2}, 
\qquad x\geq R,
\]
which again contradicts the positivity of $v/u$. Hence $L_+=0$.

Since $W$ is strictly decreasing and converges to zero at $+\infty$,
we must have
\[
W(x)>0
\qquad\text{for all }x\in\R.
\]
Fix $x_0\in\R$. For $x\leq x_0$,
\[
W(x)\geq W(x_0)>0.
\]
Therefore
\[
\left(\frac{u}{v}\right)'
=
\frac{W}{v^2}
\geq
\frac{W(x_0)}{\|v\|_\infty^2}
=:c_2>0.
\]
Integrating from $x$ to $x_0$ gives
\[
\frac{u(x_0)}{v(x_0)}
-
\frac{u(x)}{v(x)}
\geq c_2(x_0-x).
\]
The right-hand side tends to $+\infty$ as $x\to-\infty$, whereas
$u(x)/v(x)>0$. This is impossible. Hence no positive bounded solution exists.

\medskip 

\noindent\textbf{Case 3.} $0<\beta<\min\{\mu_1,\mu_2\}$. Define
\[
D:=\mu_1\mu_2-\beta^2.
\]
Then $D>0$, and
\[
a^2=
\frac{\mu_2-\beta}{D},
\qquad
b^2=
\frac{\mu_1-\beta}{D}
\]
define a positive constant solution $(a,b)$ of \eqref{equ:1}. We next discuss non-synchronized periodic solutions near $(a,b)$. Set
\[
u=a+\xi,\qquad v=b+\eta.
\]
The linearized equation at $(a,b)$ is
\begin{equation}
\binom{\xi}{\eta}''
+
B\binom{\xi}{\eta}=0,
\qquad
B=
2
\begin{pmatrix}
\mu_1a^2&\beta ab\\
\beta ab&\mu_2b^2
\end{pmatrix}.
\end{equation}
The vector $(a,b)$ is an eigenvector of $B$ with eigenvalue $2$. The
second eigenvalue is
\begin{equation}
\lambda_2
=
\frac{2(\mu_1-\beta)(\mu_2-\beta)}
{\mu_1\mu_2-\beta^2}>0.
\end{equation}
Since $D-(\mu_1-\beta)(\mu_2-\beta)=\beta(\mu_1+\mu_2-2\beta)>0$, the two frequencies satisfy
\[
0<\omega_2:=\sqrt{\lambda_2}<\omega_1:=\sqrt{2}.
\]
The hypothesis in part~(3) says precisely that $k\omega_2\ne\omega_1$ for every integer $k\geq2$. Apply Theorem~\ref{thm:lyapunov-center} with $\omega_2$ as the selected frequency. Let $\phi=(\phi_1,\phi_2)$ be a unit eigenvector of $B$ for $\lambda_2$. The periodic branch has periods $T_\varepsilon$, with $\Omega_\varepsilon:=2\pi/T_\varepsilon\to\omega_2$, and satisfies
\begin{equation}
(u_\varepsilon,v_\varepsilon)(\tau/\Omega_\varepsilon)
=(a,b)+\varepsilon\phi\cos\tau+O(\varepsilon^2)
\quad\text{in }C^2_{\mathrm{per}}([0,2\pi]).
\end{equation}
The two eigendirections are distinct, so $b\phi_1-a\phi_2\ne0$. Since $a,b>0$, both components stay positive for all sufficiently small $|\varepsilon|$. Evaluating $r_\varepsilon=u_\varepsilon/v_\varepsilon$ at phases $0$ and $\pi$ gives
\[
r_\varepsilon(0)-r_\varepsilon(T_\varepsilon/2)
=2\varepsilon\,\frac{b\phi_1-a\phi_2}{b^2}+O(\varepsilon^2).
\]
This difference is nonzero for all sufficiently small $\varepsilon\ne0$, proving part~(3). This completes the proof of Theorem \ref{THM01}. 
\end{proof}

\section{Quasiperiodic solutions}\label{Quasi}
In this section, we compute the Birkhoff normal form through degree four at the positive elliptic equilibrium and express the determinant of its twist matrix in terms of $\mu_1$, $\mu_2$ and $\beta$. Under the Diophantine and nondegeneracy conditions of Theorem~\ref{THM:quasi-asymmetric}, the local KAM theorem yields a Cantor family of invariant two-dimensional tori near the equilibrium. The trajectories on these tori give positive quasiperiodic solutions.

\begin{proof}[Proof of Theorem \ref{THM:quasi-asymmetric}]
Set
\begin{equation}\label{eq:asymmetric-parameters}
\begin{gathered}
m:=\mu_1-\beta,\qquad n:=\mu_2-\beta,\qquad
D:=\mu_1\mu_2-\beta^2=mn+\beta(m+n),\\
\sigma:=\frac{mn}{D},\qquad
\delta:=\frac{n-m}{\sqrt{mn}},\qquad
g:=\frac{D}{m+n}.
\end{gathered}
\end{equation}
Then $0<\sigma<1$ and $g>0$.

\medskip
\noindent
\textit{Step 1. Hamiltonian formulation and the positive equilibrium.}  Introduce
\[
p_u=u',\qquad p_v=v'.
\]
The system is Hamiltonian with
\begin{equation}\label{eq:H-original}
H(u,v,p_u,p_v)
=
\frac12(p_u^2+p_v^2)
-\frac12(u^2+v^2)
+\frac{\mu_1}{4}u^4
+\frac{\mu_2}{4}v^4
+\frac{\beta}{2}u^2v^2.
\end{equation}
Indeed,
\[
u'=p_u,\qquad
p_u'=u-\mu_1u^3-\beta uv^2,
\]
and similarly for $v$. A positive constant solution satisfies
\[
\mu_1U_0^2+\beta V_0^2=1,
\qquad
\beta U_0^2+\mu_2V_0^2=1.
\]
Solving this system gives
\[
U_0^2=\frac{\mu_2-\beta}{D}=\frac{n}{D},
\qquad
V_0^2=\frac{\mu_1-\beta}{D}=\frac{m}{D}.
\]
Thus $z_0:=(U_0,V_0,0,0)$ is a positive equilibrium. Let
\[
r:=\sqrt{U_0^2+V_0^2}.
\]
Define
\[
c_0:=\frac{U_0}{r}=\sqrt{\frac{n}{m+n}},
\qquad
s_0:=\frac{V_0}{r}=\sqrt{\frac{m}{m+n}}.
\]
In particular, $c_0^2+s_0^2=1$.  
Use the orthogonal change of coordinates
\begin{equation}\label{eq:rotation}
\begin{pmatrix}u\\v\end{pmatrix}
=
\begin{pmatrix}
c_0&-s_0\\
s_0&c_0
\end{pmatrix}
\begin{pmatrix}X\\Y\end{pmatrix},
\qquad
\begin{pmatrix}p_u\\p_v\end{pmatrix}
=
\begin{pmatrix}
c_0&-s_0\\
s_0&c_0
\end{pmatrix}
\begin{pmatrix}P_1\\P_2\end{pmatrix}.
\end{equation}
Applying the same orthogonal matrix to positions and momenta makes
this transformation canonical. The equilibrium becomes
\[
(X,Y,P_1,P_2)=(r,0,0,0).
\]

We first compute the quartic potential in these coordinates. Write
\[
W(u,v)
:=
\frac{\mu_1}{4}u^4
+\frac{\mu_2}{4}v^4
+\frac{\beta}{2}u^2v^2.
\]
The coefficient of $X^4$ is
\[
\frac14
\bigl(
\mu_1c_0^4+\mu_2s_0^4+2\beta c_0^2s_0^2
\bigr)
=
\frac14\left(\beta+\frac{mn}{m+n}\right)
=\frac g4.
\]
The coefficient of $X^3Y$ is
\[
c_0s_0
\bigl(
-(\mu_1-\beta)c_0^2
+(\mu_2-\beta)s_0^2
\bigr)
=
c_0s_0
\left(-\frac{mn}{m+n}+\frac{nm}{m+n}\right)
=0.
\]
The coefficient of $X^2Y^2$ is
\begin{align*}
\frac32(\mu_1+\mu_2)c_0^2s_0^2 +\frac{\beta}{2}
(c_0^4+s_0^4-4c_0^2s_0^2) & =\frac{\beta}{2} +\frac32(m+n)c_0^2s_0^2\\
&=\frac12\left(\beta+\frac{3mn}{m+n}\right)
=\frac g2(1+2\sigma).
\end{align*}
The coefficient of $XY^3$ is
\begin{align*}
c_0s_0
\bigl(
-(\mu_1-\beta)s_0^2
+(\mu_2-\beta)c_0^2
\bigr)
&=c_0s_0\frac{n^2-m^2}{m+n}\\
&=\frac{(n-m)\sqrt{mn}}{m+n} =g\delta\sigma.
\end{align*}
Finally, the coefficient of $Y^4$ is
\begin{align*}
\frac14
\bigl(
\mu_1s_0^4+\mu_2c_0^4+2\beta c_0^2s_0^2
\bigr)
&=
\frac14\left(\beta+\frac{m^3+n^3}{(m+n)^2}\right)\\
&=
\frac14\left(
\beta+\frac{mn}{m+n}
+\frac{(n-m)^2}{m+n}
\right) =\frac g4(1+\delta^2\sigma).
\end{align*}
Consequently,
\begin{equation}\label{eq:quartic-rotated}
W(c_0X-s_0Y,s_0X+c_0Y)
=
g\left[
\frac{X^4}{4}
+\frac{1+2\sigma}{2}X^2Y^2
+\delta\sigma XY^3
+\frac{1+\delta^2\sigma}{4}Y^4
\right].
\end{equation}

Now translate the equilibrium by setting
\[
X=r+q_1,\qquad Y=q_2,\qquad
p_1=P_1,\qquad p_2=P_2.
\]
Using $gr^2=1$, the Hamiltonian becomes exactly
\begin{equation}\label{eq:H-expanded}
H=H_*+H_2+H_3+H_4, \quad  H_*=-\frac{1}{4g}, 
\end{equation}
where  
\begin{equation}\label{eq:H2}
H_2
=
\frac12(p_1^2+p_2^2)
+q_1^2+\sigma q_2^2,
\end{equation}
\begin{equation}\label{eq:H3}
H_3
=
\sqrt g
\left[
q_1^3+(1+2\sigma)q_1q_2^2
+\delta\sigma q_2^3
\right],
\end{equation}
and
\begin{equation}\label{eq:H4}
H_4
=
g\left[
\frac{q_1^4}{4}
+\frac{1+2\sigma}{2}q_1^2q_2^2
+\delta\sigma q_1q_2^3
+\frac{1+\delta^2\sigma}{4}q_2^4
\right].
\end{equation} 
In particular, the linear frequencies are
\begin{equation}\label{eq:linear-frequencies}
w:=\sqrt2,
\qquad
\nu:=\sqrt{2\sigma},
\end{equation}
and the linearized eigenvalues are
\[
\pm iw,\qquad \pm i\nu.
\]
Thus, the equilibrium is elliptic and $\frac{w}{\nu}=\frac1{\sqrt\sigma}
=\rho_{\mu_1,\mu_2,\beta}$. 

\medskip
\noindent
\textit{Step 2. Diophantine frequency vector and the cubic Fourier modes.} Let $\omega:=(w,\nu)$. If $k_1\neq0$, assumption
\eqref{eq:asymmetric-diophantine} gives
\[
|k_1w+k_2\nu|
=
\nu|k_1\rho_{\mu_1,\mu_2,\beta}+k_2|
\geq
\frac{\nu\gamma}{|k_1|^\tau}
\geq
\frac{\nu\gamma}{(|k_1|+|k_2|)^\tau}.
\]
If $k_1=0$ and $k_2\neq0$, then
\[
|k_1w+k_2\nu|=\nu|k_2|
\geq
\frac{\nu}{|k_2|^\tau}.
\]
Hence
\begin{equation}\label{eq:vector-diophantine}
|k\cdot\omega|
\geq
\frac{\gamma_0}{|k|_1^\tau},
\quad
k\in\mathbb Z^2\setminus\{0\},
\qquad
\gamma_0:=\nu\min\{1,\gamma\}.
\end{equation}
In particular, there are no nontrivial resonances. Notice also that
\begin{equation}\label{eq:no-two-one}
w-2\nu\neq0,
\qquad\text{equivalently}\qquad
1-4\sigma\neq0,
\end{equation}
because otherwise $w/\nu=2$ would be rational.

Introduce the harmonic-oscillator actions and angles by
\begin{equation}\label{eq:action-angle}
\begin{aligned}
q_1&=\sqrt{\frac{2I_1}{w}}\cos\theta_1,
&
p_1&=-\sqrt{2wI_1}\sin\theta_1,\\
q_2&=\sqrt{\frac{2I_2}{\nu}}\cos\theta_2,
&
p_2&=-\sqrt{2\nu I_2}\sin\theta_2.
\end{aligned}
\end{equation}
Then
\[
H_2=wI_1+\nu I_2.
\]
We use the Poisson bracket convention
\[
\{F,G\}
=
\sum_{j=1}^2
\left(
\frac{\partial F}{\partial\theta_j}
\frac{\partial G}{\partial I_j}
-
\frac{\partial F}{\partial I_j}
\frac{\partial G}{\partial\theta_j}
\right).
\] 
Set
\begin{equation}\label{eq:Fourier-prefactors}
\mathcal A
:=
\frac{3\sqrt g}{4}\left(\frac2w\right)^{3/2},
\qquad
\mathcal B
:=
\frac{\sqrt g(1+2\sigma)}{\nu}
\sqrt{\frac2w},
\qquad
\mathcal C
:=
\frac{3\sqrt g\,\delta\sigma}{4}
\left(\frac2\nu\right)^{3/2}.
\end{equation}
Using
\[
\cos^3\theta=\frac{3\cos\theta+\cos3\theta}{4}
\]
and
\[
\cos\theta_1\cos^2\theta_2
=
\frac12\cos\theta_1
+\frac14\cos(\theta_1+2\theta_2)
+\frac14\cos(\theta_1-2\theta_2),
\]
we obtain
\begin{equation}\label{eq:H3-Fourier}
H_3
=
\sum_{k\in\mathcal K}h_k(I)\cos(k\cdot\theta),
\end{equation}
where
\[
\mathcal K
=
\{(1,0),(3,0),(1,2),(1,-2),(0,1),(0,3)\},
\]
and
\begin{equation}\label{eq:Fourier-amplitudes}
\begin{aligned}
h_{(1,0)}
&=
\mathcal A I_1^{3/2}
+\mathcal B I_1^{1/2}I_2,\\
h_{(3,0)}
&=
\frac{\mathcal A}{3}I_1^{3/2},\\
h_{(1,2)}=h_{(1,-2)}
&=
\frac{\mathcal B}{2}I_1^{1/2}I_2,\\
h_{(0,1)}
&=
\mathcal C I_2^{3/2},\\
h_{(0,3)}
&=
\frac{\mathcal C}{3}I_2^{3/2}.
\end{aligned}
\end{equation}

\medskip
\noindent
\textit{Step 3. Elimination of the cubic terms.} Define the cubic generating function
\begin{equation}\label{eq:W3}
W_3
=
\sum_{k\in\mathcal K}
\frac{h_k(I)}{k\cdot\omega}\sin(k\cdot\theta).
\end{equation}
All denominators are nonzero by \eqref{eq:vector-diophantine}.
Moreover,
\[
\{H_2,W_3\}
=
-\omega\cdot\partial_\theta W_3
=-H_3.
\]
Although written in action--angle variables, $W_3$ is a homogeneous
cubic polynomial in the Cartesian oscillator variables. Let $\Phi_{W_3}^1$ be the time-one Hamiltonian flow of $W_3$.
The Lie expansion gives
\[
H\circ\Phi_{W_3}^1
=
H+\{H,W_3\}
+\frac12\{\{H,W_3\},W_3\}
+\cdots.
\]
The cubic terms cancel. Since
$\{H_2,W_3\}=-H_3$, the quartic part is
\begin{equation}\label{eq:quartic-after-cubic}
\widehat H_4
=
H_4+\frac12\{H_3,W_3\}.
\end{equation}
Therefore, the fourth-order Birkhoff normal form is
\begin{equation}\label{eq:Z4-average}
Z_4
=
\langle H_4\rangle
+\frac12\langle\{H_3,W_3\}\rangle,
\end{equation}
where $\langle\cdot\rangle$ denotes averaging over
$\mathbb T^2$.

For completeness, we compute the cubic correction explicitly.
For a single mode
\[
F=h(I)\cos(k\cdot\theta),
\qquad
G=\frac{h(I)}{k\cdot\omega}\sin(k\cdot\theta),
\]
one has
\begin{align*}
\{F,G\} =
-\frac{h(k\cdot\partial_Ih)}{k\cdot\omega}
\left(
\sin^2(k\cdot\theta)+\cos^2(k\cdot\theta)
\right) =
-\frac{h(k\cdot\partial_Ih)}{k\cdot\omega}.
\end{align*}
Hence
\[
\frac12\langle\{F,G\}\rangle
=
-\frac{1}{4k\cdot\omega}
\,k\cdot\partial_I(h^2).
\]
Distinct modes in $\mathcal K$ have zero cross-average.
Consequently,
\begin{equation}\label{eq:cubic-correction-formula}
\frac12\langle\{H_3,W_3\}\rangle
=
-\frac14
\sum_{k\in\mathcal K}
\frac{k\cdot\partial_I(h_k^2)}{k\cdot\omega}.
\end{equation} 
The contributions of the six modes are as follows:
\begin{align}
(1,0):\quad&
-\frac{
3\mathcal A^2I_1^2
+4\mathcal A\mathcal B I_1I_2
+\mathcal B^2I_2^2
}{4w},
\label{eq:mode10}\\
(3,0):\quad&
-\frac{\mathcal A^2}{12w}I_1^2,
\label{eq:mode30}\\
(1,2):\quad&
-\frac{\mathcal B^2}{16(w+2\nu)}
\left(I_2^2+4I_1I_2\right),
\label{eq:mode12}\\
(1,-2):\quad&
-\frac{\mathcal B^2}{16(w-2\nu)}
\left(I_2^2-4I_1I_2\right),
\label{eq:mode1minus2}\\
(0,1):\quad&
-\frac{3\mathcal C^2}{4\nu}I_2^2,
\label{eq:mode01}\\
(0,3):\quad&
-\frac{\mathcal C^2}{12\nu}I_2^2.
\label{eq:mode03}
\end{align}
Summing these expressions gives
\begin{align}
\frac12\langle\{H_3,W_3\}\rangle
={}&
-\frac{5\mathcal A^2}{6w}I_1^2
-\frac{\mathcal A\mathcal B}{w}I_1I_2
-\frac{\mathcal B^2}{4w}I_2^2
-\frac{5\mathcal C^2}{6\nu}I_2^2
\nonumber\\
&-
\frac{\mathcal B^2}{16}
\left[
\frac{I_2^2+4I_1I_2}{w+2\nu}
+
\frac{I_2^2-4I_1I_2}{w-2\nu}
\right].
\label{eq:full-cubic-correction}
\end{align}

\medskip
\noindent
\textit{Step 4. The quartic average and the normal-form coefficients.} 
The elementary averages are
\[
\langle q_1^4\rangle=\frac{3I_1^2}{2w^2},
\qquad
\langle q_2^4\rangle=\frac{3I_2^2}{2\nu^2},
\]
\[
\langle q_1^2q_2^2\rangle=\frac{I_1I_2}{w\nu},
\qquad
\langle q_1q_2^3\rangle=0.
\]
Thus
\begin{equation}\label{eq:H4-average}
\langle H_4\rangle
=
\frac{3g}{8w^2}I_1^2
+\frac{g(1+2\sigma)}{2w\nu}I_1I_2
+\frac{3g(1+\delta^2\sigma)}{8\nu^2}I_2^2.
\end{equation}
We write
\begin{equation}\label{eq:Z4-coefficients}
Z_4=z_{20}I_1^2+z_{11}I_1I_2+z_{02}I_2^2.
\end{equation}
From \eqref{eq:Fourier-prefactors},
\[
\mathcal A^2=\frac{9g}{2w^3},
\qquad
\mathcal B^2=\frac{2g(1+2\sigma)^2}{w\nu^2},
\qquad
\mathcal C^2=\frac{9g\delta^2\sigma^2}{2\nu^3},
\]
and
\[
\mathcal A\mathcal B
=
\frac{3g(1+2\sigma)}{w^2\nu}.
\]
Using also
\[
\frac1{w+2\nu}+\frac1{w-2\nu}
=
\frac{2w}{w^2-4\nu^2},
\]
\[
\frac1{w+2\nu}-\frac1{w-2\nu}
=
-\frac{4\nu}{w^2-4\nu^2},
\]
we obtain
\begin{equation}\label{eq:z20-unsimplified}
z_{20}
=
\frac{3g}{8w^2}
-\frac{15g}{4w^4},
\end{equation}
\begin{equation}\label{eq:z11-unsimplified}
z_{11}
=
\frac{g(1+2\sigma)}{2w\nu}
-\frac{3g(1+2\sigma)}{w^3\nu}
+\frac{2g(1+2\sigma)^2}
{w\nu(w^2-4\nu^2)},
\end{equation}
and
\begin{align}
z_{02}
={}
\frac{3g(1+\delta^2\sigma)}{8\nu^2}
-\frac{15g\delta^2\sigma^2}{4\nu^4}
-\frac{g(1+2\sigma)^2}{2w^2\nu^2} 
-\frac{g(1+2\sigma)^2}
{4\nu^2(w^2-4\nu^2)}.
\label{eq:z02-unsimplified}
\end{align}
Since
\[
w^2=2,\qquad
\nu^2=2\sigma,\qquad
w\nu=2\sqrt\sigma,\qquad
w^2-4\nu^2=2(1-4\sigma),
\]
these coefficients simplify as follows:
\[
z_{20}
=
\frac{3g}{16}-\frac{15g}{16}
=
-\frac{3g}{4},
\]
and
\begin{align*}
z_{11}=
\frac{g}{2\sqrt\sigma}
\left[
-(1+2\sigma)
+\frac{(1+2\sigma)^2}{1-4\sigma}
\right] =
\frac{3g\sqrt\sigma(1+2\sigma)}{1-4\sigma}.
\end{align*}
For the last coefficient,
\begin{align*}
z_{02}
&=
\frac{3g}{16\sigma}
-\frac{g(1+2\sigma)^2}{8\sigma}
-\frac{g(1+2\sigma)^2}{16\sigma(1-4\sigma)}
-\frac{3g\delta^2}{4}\\
&=
\frac{g}{16\sigma(1-4\sigma)}
\left[
3(1-4\sigma)
-2(1+2\sigma)^2(1-4\sigma)
-(1+2\sigma)^2
\right]
-\frac{3g\delta^2}{4}.
\end{align*}
The polynomial in brackets is
\[
3(1-4\sigma)
-2(1+2\sigma)^2(1-4\sigma)
-(1+2\sigma)^2
=
4\sigma(8\sigma^2+5\sigma-4).
\]
Therefore,
\begin{equation}\label{eq:Z4-final}
Z_4
=
-\frac{3g}{4}I_1^2
+
\frac{3g\sqrt\sigma(1+2\sigma)}{1-4\sigma}I_1I_2
+
\frac g4
\left[
\frac{8\sigma^2+5\sigma-4}{1-4\sigma}
-3\delta^2
\right]I_2^2.
\end{equation} 
To finish the fourth-order normalization, expand
\[
\widehat H_4-Z_4
=
\sum_{k\neq0}F_k(I)e^{ik\cdot\theta}.
\]
The generating function
\[
W_4
=
\sum_{k\neq0}
\frac{F_k(I)}{i\,k\cdot\omega}e^{ik\cdot\theta}
\]
satisfies
\[
\{H_2,W_4\}=-(\widehat H_4-Z_4).
\]
It is a homogeneous quartic polynomial in Cartesian variables.
Its time-one flow eliminates the remaining quartic terms. Consequently, there is a real analytic canonical transformation,
tangent to the identity, such that
\begin{equation}\label{eq:BNF-four}
H\circ\Phi
=
H_*+\omega\cdot I+\frac12 I^{\mathsf T}AI
+O(\|(q,p)\|^5),
\end{equation}
where
\begin{equation}\label{eq:twist-matrix}
A
=
g
\begin{pmatrix}
-\dfrac32
&
\dfrac{3\sqrt\sigma(1+2\sigma)}{1-4\sigma}
\\[3mm]
\dfrac{3\sqrt\sigma(1+2\sigma)}{1-4\sigma}
&
\dfrac12
\left[
\dfrac{8\sigma^2+5\sigma-4}{1-4\sigma}
-3\delta^2
\right]
\end{pmatrix}.
\end{equation}
By \eqref{eq:twist-matrix}, we obtain 
\begin{align*}
\frac{\det A}{g^2}
&=
-\frac34
\left[
\frac{8\sigma^2+5\sigma-4}{1-4\sigma}
-3\delta^2
\right]
-
\frac{9\sigma(1+2\sigma)^2}{(1-4\sigma)^2}\\
&=
\frac{
-3(8\sigma^2+5\sigma-4)(1-4\sigma)
-36\sigma(1+2\sigma)^2
+9\delta^2(1-4\sigma)^2
}{
4(1-4\sigma)^2
}.
\end{align*}
Now
\[
(8\sigma^2+5\sigma-4)(1-4\sigma)
=
-32\sigma^3-12\sigma^2+21\sigma-4,
\]
so
\begin{align*}
&-3(8\sigma^2+5\sigma-4)(1-4\sigma)
-36\sigma(1+2\sigma)^2\\
&\qquad
=
12-99\sigma-108\sigma^2-48\sigma^3\\
&\qquad
=
3(4-33\sigma-36\sigma^2-16\sigma^3).
\end{align*}
Thus
\begin{equation}\label{eq:twist-determinant}
\det A
=
\frac{3g^2}{4(1-4\sigma)^2}
\left[
4-33\sigma-36\sigma^2-16\sigma^3
+3\delta^2(1-4\sigma)^2
\right].
\end{equation}
Since $g>0$ and $1-4\sigma\neq0$, assumption
\eqref{eq:asymmetric-nondegeneracy} is precisely
\[
\det A\neq0.
\]

\medskip
\noindent
\textit{Step 5. Application of the local KAM theorem.}
The Hamiltonian is real analytic, and \eqref{eq:vector-diophantine} implies that the components of $\omega$ are rationally independent. The Birkhoff normal form therefore exists as a formal series $N(I)$, since at each degree the homological equation has only finitely many nonzero divisors to invert. By \eqref{eq:BNF-four}, its formal frequency map begins with
\[
\nabla N(I)=\omega+AI+O(|I|^2).
\]
If $c\in\R^2$ satisfies $c\cdot\nabla N(I)\equiv0$ as a formal identity, comparison of the linear terms gives $A^{\mathsf T}c=0$. Equation~\eqref{eq:twist-determinant} and the hypothesis \eqref{eq:asymmetric-nondegeneracy} give $\det A\ne0$, hence $c=0$. This verifies R\"ussmann nondegeneracy of the formal normal form.
The elliptic-equilibrium theorem of Eliasson, Fayad and Krikorian \cite[Theorem~1.4]{EFK} now gives real analytic invariant Lagrangian tori of positive total measure in every neighborhood of $z_0$. For the classical result under the twist condition $\det A\ne0$ verified here, see Arnol'd \cite{Arnold63}. The tori form Cantor families, with Diophantine translation frequencies. Write each two-dimensional torus as
\[
\mathcal T_\lambda=K_\lambda(\mathbb T^2),
\]
where $K_\lambda$ is an analytic embedding and
\[
\varphi_H^x\bigl(K_\lambda(\theta)\bigr)
=
K_\lambda(\theta+x\Omega_\lambda),
\]
with $\Omega_\lambda\in\mathbb R^2$ Diophantine.

Choose the invariant tori in a sufficiently small neighborhood
of $z_0$ contained in
\[
\left\{
|u-U_0|<\frac{U_0}{2},
\quad
|v-V_0|<\frac{V_0}{2}
\right\}.
\]
Every orbit on such a torus is defined for all $x\in\mathbb R$,
and its position components satisfy
\[
u(x)\geq\frac{U_0}{2}>0,
\qquad
v(x)\geq\frac{V_0}{2}>0.
\]
The components have the representation
\[
u(x)=\mathcal U_\lambda(\theta_0+x\Omega_\lambda),
\qquad
v(x)=\mathcal V_\lambda(\theta_0+x\Omega_\lambda),
\]
where $\mathcal U_\lambda,\mathcal V_\lambda$ are analytic
functions on $\mathbb T^2$.

Because $\Omega_\lambda$ is Diophantine, its components are
rationally independent. Hence the linear flow on $\mathbb T^2$
has no periodic orbit. Since $K_\lambda$ is an embedding,
the corresponding phase-space orbit is not periodic.
It follows that the pair $(u,v)$ is nonconstant and nonperiodic:
otherwise its derivatives would have the same period and the
phase-space orbit would be periodic. 
In fact, each component is individually nonperiodic.
If $u$ had a period $T>0$, the first equation and positivity would give
\[
v(x)^2
=
\frac{u(x)-u''(x)-\mu_1u(x)^3}{\beta u(x)},
\]
so $v^2$, and therefore $v>0$, would have the same period.
This would make the pair periodic, a contradiction.
The argument for $v$ is identical. This completes the proof of Theorem \ref{THM:quasi-asymmetric}.  
\end{proof}

\section{Semi-Delaunay solutions}\label{semi-localized} 
To prove Theorem~\ref{thm:mainsemi}, we start from the decoupled solution $(U_*,V_a)$, which is homoclinic to the periodic orbit with profile $(0,V_a)$. For fixed small $a>0$, a simple zero of the Melnikov function gives a transverse intersection of the stable and unstable manifolds on the energy surface for sufficiently small $\beta>0$. Uniform tail estimates and a scalar nonoscillation argument then establish positivity of the resulting semi-Delaunay solution.

Define
\[
H_v(v,q)
=
\frac12q^2-\frac12v^2+\frac{\mu_2}{4}v^4.
\]
The point $(v_*,0)$ is a strict nondegenerate minimum of $H_v$. 
Writing
\[
V_a=v_*+w_a,
\]
equation \eqref{eq:Va} becomes
\begin{equation}
w_a''+2w_a
=
-3\sqrt{\mu_2}\,w_a^2-\mu_2w_a^3,
\qquad
w_a(0)=a,\quad w_a'(0)=0.
\label{eq:w}
\end{equation}
Its conserved energy, measured relative to the equilibrium, is
\begin{equation}
\frac12(w_a')^2+P(w_a)=P(a),
\qquad
P(w)=w^2+\sqrt{\mu_2}\,w^3+\frac{\mu_2}{4}w^4.
\label{eq:w-energy}
\end{equation} 
Since $P''(0)=2>0$, the sufficiently small positive energy levels
surrounding $(w,w')=(0,0)$ are regular closed curves.
Consequently, for all sufficiently small $a\ne0$, the solution
$w_a$ is nonconstant and periodic.
Moreover, since $P(w)$ is comparable to $w^2$ near zero,
\eqref{eq:w-energy} gives
\begin{equation}
\sup_{x\in\R}
\bigl(|w_a(x)|+|w_a'(x)|\bigr)
\le C|a|,
\label{eq:w-bound}
\end{equation}
where $C$ is independent of sufficiently small $a$.
After decreasing the allowed size of $a$, this implies
\[
V_a(x)\ge \frac{v_*}{2}>0
\qquad (x\in\R).
\]
Finally, uniqueness for \eqref{eq:Va} implies
\[
V_a(-x)=V_a(x).
\]

We shall need an expansion that can legitimately be integrated over
the whole real line.

\begin{lemma}[A weighted small-amplitude expansion]
\label{lem:weighted}
For all sufficiently small $a$, one has
\begin{equation}
(V_a')^2+V_aV_a''
=
-2av_*\cos(\sqrt2x)+E_a(x),
\label{eq:weighted-expansion}
\end{equation}
where
\begin{equation}
|E_a(x)|\le Ca^2(1+|x|) ~~~ \forall ~ x\in\R,
\label{eq:weighted-remainder}
\end{equation}
and $C$ is independent of sufficiently small $a$.
\end{lemma}

\begin{proof}
Set $r_a(x)=w_a(x)-a\cos(\sqrt2x)$.  
Then
\[
r_a''+2r_a
=
f_a(x),
\qquad
r_a(0)=r_a'(0)=0,
\]
where
\[
f_a(x)
=
-3\sqrt{\mu_2}\,w_a(x)^2-\mu_2w_a(x)^3.
\]
By \eqref{eq:w-bound},
\[
|f_a(x)|\le Ca^2  \quad \forall ~ x\in\R.  
\]
The variation-of-constants formula gives
\[
r_a(x)
=
\frac1{\sqrt2}
\int_0^x
\sin\bigl(\sqrt2(x-s)\bigr)f_a(s)\,ds.
\]
Hence, $|r_a(x)|+|r_a'(x)| \le Ca^2|x|$ and therefore
\[ 
|r_a''(x)|
\le Ca^2(1+|x|).
\]
Using \eqref{eq:w} and \eqref{eq:w-bound}, we also have
\[
|w_a''(x)|\le C|a|.
\]
Thus, 
\begin{align*}
(V_a')^2+V_aV_a''
&=(w_a')^2+(v_*+w_a)w_a''\\
&=-2av_*\cos(\sqrt2x)
  +v_*r_a''+(w_a')^2+w_aw_a''.
\end{align*}
The required estimate follows.
\end{proof}


\begin{proof}[Proof of Theorem \ref{thm:mainsemi}]
Fix a sufficiently small $a>0$. We construct the solution for $\beta>0$ by perturbing the system at $\beta=0$.

\medskip
\noindent
\textit{Step 1. Hamiltonian structure and hyperbolicity.} Introduce
\[
p=u',
\qquad q=v',
\qquad z=(u,p,v,q).
\]
The Hamiltonian is
\begin{equation}
H_\beta(u,p,v,q)
=
\frac12(p^2+q^2)
-\frac12(u^2+v^2)
+\frac{\mu_1}{4}u^4
+\frac{\mu_2}{4}v^4
+\frac{\beta}{2}u^2v^2.
\label{eq:H}
\end{equation}
We also write
\[
H_u(u,p)
=
\frac12p^2-\frac12u^2+\frac{\mu_1}{4}u^4,
\]
so that
\[
H_\beta=H_u+H_v+\frac{\beta}{2}u^2v^2.
\]
The plane $\{u=p=0\}$ is invariant, and the
restricted equation on this plane is independent of $\beta$.
Consequently, the curve
\[
\Gamma_a=\{(0,0,V_a(t),V_a'(t)):t\in\R\}
\]
is the same periodic orbit.
Its energy is $h_a=H_v(v_*+a,0)$. Let   
\[
\mathcal E_{\beta,a}
=
\{H_\beta=h_a\}.
\]
For the fixed $a>0$, this is a smooth three-dimensional hypersurface
near $\Gamma_a$, since
\[
dH_\beta|_{\Gamma_a}=dH_v|_{\Gamma_a}\ne0.
\] 
The normal variational equation along $\Gamma_a$ is
\begin{equation}
\xi''=(1-\beta V_a(x)^2)\xi.
\label{eq:normal}
\end{equation}
At $\beta=0$, its Floquet multipliers are
\[
e^{T_a},
\quad e^{-T_a}.
\]
Consequently, the two-dimensional Poincare return map on
$\mathcal E_{0,a}$ has a hyperbolic fixed point.
Since the return map depends smoothly on $\beta$ in a neighborhood of zero, its fixed point remains hyperbolic there. In the proof of the theorem we take $0\le\beta<\varepsilon_a$ with $\varepsilon_a>0$ sufficiently small.
Thus $\Gamma_a$ is a hyperbolic periodic orbit within the fixed energy surface 
$\mathcal E_{\beta,a}$.
Its stable and unstable manifolds in that surface are
two-dimensional.

To identify the energy surfaces near $\Gamma_a$ as $\beta$ varies, put $\gamma_a(t)=(V_a(t),V_a'(t))$ and write
$(v,q)=\gamma_a(t)+s\nabla H_v(\gamma_a(t))$, where $t$ is taken modulo $T_a$. This gives tubular coordinates along the regular closed curve $\gamma_a$.
At $(u,p,s)=(0,0,0)$, the derivative of $H_\beta$ in $s$ is $|\nabla H_v(\gamma_a(t))|^2>0$. The energy equation therefore determines $s$ smoothly in $(u,p,t,\beta)$ and gives common coordinates $(u,p,t)$ for the restricted flows.
The stable-manifold theorem for hyperbolic periodic orbits \cite[Theorems~12.8 and~12.10]{Teschl} gives smooth local stable and unstable manifolds depending smoothly on $\beta$, with exponential convergence to an asymptotic phase.
The normal multipliers remain uniformly separated from the unit circle on a sufficiently small closed parameter interval. The local neighborhoods and exponential bounds can thus be chosen uniformly on that interval.
At $\beta=0$, the positive homoclinic solution of the scalar
$u$-equation is
\[
U_*(x)=\sqrt{\frac2{\mu_1}}\,\sech x.
\]
Accordingly,
\begin{equation}
z_{0,\theta}(x)
=
\bigl(
U_*(x),U_*'(x),V_a(x+\theta),V_a'(x+\theta)
\bigr)
\label{eq:unperturbed-family}
\end{equation}
is homoclinic to $\Gamma_a$ for every $\theta$.

\medskip
\noindent
\textit{Step 2. A precise splitting construction.} Set
\[
A=U_*(0)=\sqrt{\frac2{\mu_1}}.
\]
Near $z_{0,0}(0)$, use the section
\[
\Sigma_{\beta,a}
=
\mathcal E_{\beta,a}\cap\{p=0\}.
\]
This is transverse to the flow, because at $\beta=0$,
\[
p'=A-\mu_1A^3=-A\ne0.
\]

We next construct coordinates $(\theta,I)$ on this section with
\[
I=H_u.
\]
The derivative
\[
\frac{d}{du}H_u(u,0)\bigg|_{u=A}
=
-A+\mu_1A^3=A
\]
is nonzero. Hence there exists a smooth function $r(I)$ near
$I=0$ such that $r(0)=A$ and $H_u(r(I),0)=I$.
Since $\nabla H_v(\gamma_a(\theta))\ne0$, the map
\[
(\theta,s)
\longmapsto
\gamma_a(\theta)+s\nabla H_v(\gamma_a(\theta))
\]
is a local coordinate chart near $\gamma_a(0)$.
Indeed, its two coordinate vectors at $s=0$ are tangent and
normal to the regular level curve of $H_v$. 
Write
\[
(v,q)
=
\gamma_a(\theta)+s\nabla H_v(\gamma_a(\theta)).
\]
The energy constraint is
\[
I+H_v(v,q)+\frac{\beta}{2}r(I)^2v^2=h_a.
\]
At $(I,s,\beta)=(0,0,0)$, its derivative with respect to $s$ is
\[
|\nabla H_v(\gamma_a(\theta))|^2>0.
\]
The implicit function theorem therefore determines
\[
s=s(\theta,I,\beta).
\]
This gives a smooth chart
\[
K_\beta(\theta,I)\in\Sigma_{\beta,a}
\]
satisfying
\[
H_u(K_\beta(\theta,I))=I,
\qquad
K_0(\theta,0)=z_{0,\theta}(0).
\]

Choose a sufficiently large fixed $L>0$.
For $\theta$ in a sufficiently small fixed interval about zero,
the points $z_{0,\theta}(L)$ and $z_{0,\theta}(-L)$ lie in the
interiors of fixed local stable and unstable manifolds of
$\Gamma_a$, respectively. 
Continue these local manifold patches in $\beta$, and transport
them by the flow to the section near $x=0$.
Transversality of the section and smooth dependence of the flow
show that their intersections with $\Sigma_{\beta,a}$ are smooth
curves. Since at $\beta=0$ both curves are $I=0$, they can be written
as
\[
I=I^s(\theta,\beta),
\qquad
I=I^u(\theta,\beta).
\]
These functions are at least $C^2$ in $(\theta,\beta)$, and
\[
I^s(\theta,0)=I^u(\theta,0)=0.
\] 
Define
\begin{equation}
D_a(\theta,\beta)
=
I^u(\theta,\beta)-I^s(\theta,\beta).
\label{eq:D}
\end{equation}
Then
\[
D_a(\theta,\beta)=0
\]
if and only if the selected stable and unstable branches intersect
at the same point of the section.

For later use, denote by
\[
z^s_{\theta,\beta}(x),
\qquad x\ge0,
\]
the forward orbit starting at
$K_\beta(\theta,I^s(\theta,\beta))$, and by
\[
z^u_{\theta,\beta}(x),
\qquad x\le0,
\]
the backward orbit starting at
$K_\beta(\theta,I^u(\theta,\beta))$. 
The preceding construction uses finite-time continuations of
fixed local manifold patches. Consequently, after decreasing the
parameter neighborhoods, there exist $C,\kappa>0$, independent of
$\theta$ and $\beta$ in these neighborhoods, and asymptotic phases
$\phi^s_{\theta,\beta}$ and $\phi^u_{\theta,\beta}$ such that
\begin{align}
\left|
z^s_{\theta,\beta}(x)
-
(0,0,\gamma_a(x+\phi^s_{\theta,\beta}))
\right|
&\le Ce^{-\kappa(x-L)},
\quad x\ge L,
\label{eq:uniform-stable}\\
\left|
z^u_{\theta,\beta}(x)
-
(0,0,\gamma_a(x+\phi^u_{\theta,\beta}))
\right|
&\le Ce^{-\kappa(-x-L)},
\quad x\le-L.
\label{eq:uniform-unstable}
\end{align}
Here and below, $(0,0,\gamma_a(t))$ denotes the corresponding
point in $\R^4$. 
The uniformity follows from the common hyperbolicity gap of the
Poincare maps and the smooth family of local manifold patches.
In particular, these estimates concern a prescribed local
continuation of the unperturbed homoclinic branches, not arbitrary
homoclinic orbits.

\medskip
\noindent 
\textit{Step 3. Derivation of the Melnikov function.} Along every solution of \eqref{equ:1}, 
\begin{equation}
\frac{d}{dx}H_u(u,p)
=
p(p'-u+\mu_1u^3)
=
-\beta puv^2.
\label{eq:Hu-identity}
\end{equation} 
Write the coordinates of the stable and unstable half-orbits as 
\[
z^\sigma_{\theta,\beta}
=
(u^\sigma,p^\sigma,v^\sigma,q^\sigma),
\qquad \sigma=s,u.
\]
Since $H_u$ tends to zero at the asymptotic periodic orbit,
integration of \eqref{eq:Hu-identity} gives
\begin{align}
I^u(\theta,\beta)
&=
-\beta\int_{-\infty}^0
p^u(x)u^u(x)(v^u(x))^2\,dx,
\label{eq:Iu}\\
I^s(\theta,\beta)
&=
\beta\int_0^\infty
p^s(x)u^s(x)(v^s(x))^2\,dx.
\label{eq:Is}
\end{align} 
The integrals converge absolutely.
Moreover, \eqref{eq:uniform-stable}--\eqref{eq:uniform-unstable}
provide an integrable majorant independent of nearby
$(\theta,\beta)$: the factors $u^\sigma$ and $p^\sigma$ decay
exponentially, while $v^\sigma$ remains uniformly bounded.
On bounded intervals, the half-orbits depend smoothly on
$(\theta,\beta)$. 
At $\beta=0$, both half-orbits are restrictions of $z_{0,\theta}$. The dominated convergence theorem yields 
\begin{equation}
\partial_\beta D_a(\theta,0) 
=
M_a(\theta),
\label{eq:D-derivative}
\end{equation}
where
\begin{align}
M_a(\theta)
&=
-\int_{\R}
U_*(x)U_*'(x)V_a(x+\theta)^2\,dx
\label{eq:M-first}\\
&=
\int_{\R}
U_*(x)^2V_a(x+\theta)V_a'(x+\theta)\,dx.
\label{eq:M-second}
\end{align}
The second identity follows by integration by parts, since $U_*$ decays exponentially and $V_a$ is bounded.
Thus the variation of the unperturbed first integral $H_u$ gives the Melnikov function directly from \eqref{eq:Hu-identity}. For the general autonomous Hamiltonian formulation, see \cite{Robinson}.

Since $U_*^2$ and $V_a$ are even and $V_a'$ is odd,
\begin{equation}
M_a(0)=0.
\label{eq:M-zero}
\end{equation}
All derivatives of the fixed periodic function $V_a$ are bounded.
Thus differentiation under the integral sign in
\eqref{eq:M-second} is justified by exponential decay of $U_*^2$,
and
\begin{equation}
M_a'(\theta)
=
\int_{\R}U_*(x)^2
\left((V_a')^2+V_aV_a''\right)(x+\theta)\,dx.
\label{eq:M-prime}
\end{equation}
Applying Lemma~\ref{lem:weighted} at $\theta=0$ gives
\begin{equation}
M_a'(0)
=
-2av_*\int_{\R}U_*(x)^2\cos(\sqrt2x)\,dx
+O(a^2),
\label{eq:M-expansion}
\end{equation}
because
\[
\int_{\R}U_*(x)^2(1+|x|)\,dx<\infty.
\]
For completeness, the Fourier integral needed here is
\begin{equation}
\int_{\R}\sech^2x\,e^{i\omega x}\,dx
=
\frac{\pi\omega}{\sinh(\pi\omega/2)}
\qquad (\omega>0).
\label{eq:Fourier}
\end{equation}
Indeed, the substitution $t=e^{2x}$ gives
\[
\int_{\R}\sech^2x\,e^{i\omega x}\,dx
=
2\int_0^\infty
\frac{t^{i\omega/2}}{(1+t)^2}\,dt
=
2\Gamma(1+i\omega/2)\Gamma(1-i\omega/2),
\]
which equals the right-hand side of \eqref{eq:Fourier} by the
Gamma reflection formula.
Taking real parts and using $U_*^2=(2/\mu_1)\sech^2x$, we obtain
\[
\int_{\R}U_*(x)^2\cos(\sqrt2x)\,dx
=
\frac{2\pi\sqrt2}
{\mu_1\sinh(\pi/\sqrt2)}.
\]
Consequently,
\begin{equation}
M_a'(0)
=
-\frac{4\pi\sqrt2\,v_*}
{\mu_1\sinh(\pi/\sqrt2)}\,a
+O(a^2).
\label{eq:M-nondegenerate}
\end{equation}
It follows that there exists $a_0>0$ such that
\[
M_a'(0)\ne0
\qquad\text{whenever }0<a<a_0.
\]
Thus, $\theta=0$ is a simple zero of $M_a$.

\medskip
\noindent 
\textit{Step 4. Persistence of the homoclinic orbit.} Take $a\in(0,a_0)$ as above. Because $D_a$ is $C^2$ and $D_a(\theta,0)=0$, define
\begin{equation}
F_a(\theta,\beta)
=
\int_0^1
\partial_\beta D_a(\theta,t\beta)\,dt.
\label{eq:F-definition}
\end{equation}
Then $F_a$ is $C^1$ and
\begin{equation}
D_a(\theta,\beta)=\beta F_a(\theta,\beta).
\label{eq:D-factorization}
\end{equation}
Furthermore, \eqref{eq:D-derivative} implies
\[
F_a(\theta,0)=M_a(\theta).
\]
In particular,
\[
F_a(0,0)=0,
\qquad
\partial_\theta F_a(0,0)=M_a'(0)\ne0.
\]
The implicit function theorem gives a $C^1$ function $\theta_a$ near $\beta=0$ with $\theta_a(0)=0$ and
\[
F_a(\theta_a(\beta),\beta)=0.
\]
Restricting this branch to $0<\beta<\varepsilon_a$ and decreasing $\varepsilon_a$ if necessary, we obtain
\[
D_a(\theta_a(\beta),\beta)=0.
\]
Define
\[
z_{\beta,a}(0)
=
K_\beta\bigl(
\theta_a(\beta),
I^s(\theta_a(\beta),\beta)
\bigr).
\]
This point also lies on the selected unstable branch.
Uniqueness of solutions therefore joins its stable and unstable
half-orbits into a solution
\[
z_{\beta,a}(x)
=
\bigl(
u_{\beta,a}(x),u_{\beta,a}'(x),
v_{\beta,a}(x),v_{\beta,a}'(x)
\bigr),
\qquad x\in\R.
\]
The solution is homoclinic to $\Gamma_a$.
It is nontrivial because
\[
u_{\beta,a}(0)\to  A>0.
\] 
By construction,
\[
u_{\beta,a}'(0)=0,
\qquad
z_{\beta,a}(0)\to z_{0,0}(0).
\]
Smooth dependence for the initial-value problem gives convergence
on every bounded interval. The differential equations then imply
\[
(u_{\beta,a},v_{\beta,a})
\longrightarrow(U_*,V_a)
\quad\text{in }C^2_{\mathrm{loc}}(\R;\R^2)
\quad\text{as }\beta\downarrow0.
\] 
The uniform estimates
\eqref{eq:uniform-stable}--\eqref{eq:uniform-unstable}, evaluated at
$\theta=\theta_a(\beta)$, give the exponential asymptotics
\eqref{eq:asymptotic}.
Finally, for all sufficiently small $\beta>0$,
\[
\partial_\theta D_a(\theta_a(\beta),\beta)
=
\beta\,
\partial_\theta F_a(\theta_a(\beta),\beta)
\ne0.
\]
Thus, the two curves in the section intersect transversely.
Equivalently, the stable and unstable manifolds intersect
transversely within $\mathcal E_{\beta,a}$.

\medskip
\noindent 
\textit{Step 5. Uniform tail estimates and a positive lower bound for the second component.}  We record explicitly the uniformity needed for positivity. All constants in this step may depend on the fixed $a$. After decreasing $\varepsilon_a$, there exist $L,C,\kappa>0$,
uniform for $0<\beta<\varepsilon_a$, such that
\begin{align}
&|u_{\beta,a}(x)|+|u_{\beta,a}'(x)| \notag\\
&\quad
+|v_{\beta,a}(x)-V_a(x+\phi_\pm(\beta))|
+|v_{\beta,a}'(x)-V_a'(x+\phi_\pm(\beta))|
\le
Ce^{-\kappa(|x|-L)}
\label{eq:uniform-tail}
\end{align}
on the corresponding tails $x\ge L$ and $x\le-L$. 
There also exists $B>0$, independent of sufficiently small
$\beta>0$, such that
\begin{equation}
|v_{\beta,a}(x)|\le B, 
\quad x\in\R. 
\label{eq:B}
\end{equation}
Indeed, this follows from \eqref{eq:uniform-tail} on the tails 
and compact-interval convergence on $[-L,L]$. 
Choose $\rho>0$ such that
\begin{equation}
\mu_1\rho^2\le\frac14.
\label{eq:rho}
\end{equation}
Using \eqref{eq:uniform-tail}, choose a single $T\ge L$ such that
\begin{equation}
|u_{\beta,a}(x)|+|u_{\beta,a}'(x)|\le\rho, 
\quad  |x|\ge T 
\label{eq:u-tail-small}
\end{equation}
and
\begin{equation}
|v_{\beta,a}(x)-V_a(x+\phi_\pm(\beta))|
\le\frac{m_a}{2}, 
\quad  |x| \ge T 
\label{eq:v-tail-close}
\end{equation}
for every sufficiently small $\beta>0$.
The essential point is that $T$ is fixed before making the final
restriction on $\beta$. It is not a tail radius chosen separately
for each solution.

From \eqref{eq:v-tail-close} and the definition of $m_a$,
\[
v_{\beta,a}(x)
\ge V_a(x+\phi_\pm(\beta))-\frac{m_a}{2}
\ge\frac{m_a}{2}, 
\quad   |x| \ge T.
\] 
On the fixed interval $[-T,T]$, compact-interval convergence
allows us to decrease the parameter range once more so that
\[
\sup_{|x|\le T}|v_{\beta,a}(x)-V_a(x)|
\le\frac{m_a}{2}.
\]
Therefore
\[
v_{\beta,a}(x)\ge\frac{m_a}{2}, 
\quad  |x|\le T. 
\]
Combining the core and tail estimates yields
\begin{equation}
\inf_{x\in\R}v_{\beta,a}(x)
\ge\frac{m_a}{2}>0.
\label{eq:v-positive-final}
\end{equation}

\medskip
\noindent 
\textit{Step 6. Strict positivity of the first component.} We first state the elementary nonoscillation fact used below.

\begin{lemma}
\label{lem:nonoscillation}
Let $q\in C([T,\infty))$ satisfy $q(x)\ge c>0$, and suppose that
$y\in C^2([T,\infty))$ solves
\[
y''=q(x)y.
\]
Assume that $y(x)\to0$ and $y'(x)\to0$ as $x\to\infty$. If $y(T)>0$, then
\[
y(x)>0,  \quad x\ge T. 
\]
\end{lemma}

\begin{proof}
Suppose that $y(x_0)=0$ for some $x_0\ge T$.
Multiplying the equation by $y$ and integrating over $[x_0,R]$
gives
\[
\int_{x_0}^R
\bigl((y')^2+q(x)y^2\bigr)\,dx
=
y(R)y'(R).
\]
As $R\to\infty$, the right-hand side tends to zero.
The left-hand side is nonnegative and nondecreasing in $R$.
It must therefore vanish identically.
Since $q\ge c>0$, this implies $y\equiv0$ on $[x_0,\infty)$. 
Uniqueness for the linear initial-value problem then implies
$y\equiv0$ on $[T,\infty)$, contradicting $y(T)>0$.
Thus $y$ has no zero, and its sign is positive throughout.
\end{proof}

We now apply this lemma to the constructed solution. For the fixed $T$ chosen above, set
\[
m_{U_*}=\min_{|x|\le T}U_*(x)>0.
\]
By compact-interval convergence, after decreasing the parameter
range,
\[
\sup_{|x|\le T}|u_{\beta,a}(x)-U_*(x)|<\frac{m_{U_*}}{2}.
\]
Hence, 
\begin{equation}
u_{\beta,a}(x)\ge\frac{m_{U_*}}{2}>0, 
\quad |x|\le T. 
\label{eq:u-core-positive}
\end{equation}
Write the first equation as
\[
u_{\beta,a}''=Q_{\beta,a}(x)u_{\beta,a},
\]
where
\[
Q_{\beta,a}(x)
=
1-\beta v_{\beta,a}(x)^2
-\mu_1u_{\beta,a}(x)^2.
\] 
Choose $\beta>0$ small enough that $\beta B^2\le\frac14$. 
Using \eqref{eq:rho}, \eqref{eq:u-tail-small}, and \eqref{eq:B},
we obtain
\[
Q_{\beta,a}(x)
\ge
1-\beta B^2-\mu_1\rho^2
\ge\frac12, 
\quad |x|\ge T. 
\] 
On the right tail, the exponential asymptotics give
\[
u_{\beta,a}(x),u_{\beta,a}'(x)\to0
\quad  \text{as} x\to\infty,
\]
while \eqref{eq:u-core-positive} gives $u_{\beta,a}(T)>0$.
Lemma~\ref{lem:nonoscillation} yields
\[
u_{\beta,a}(x)>0, 
\quad x\ge T.
\]
On the left tail, apply the same lemma to
\[
y(s)=u_{\beta,a}(-s),
\qquad s\ge T.
\]
This gives
\[
u_{\beta,a}(x)>0, 
\quad  x\le-T.
\]
Together with \eqref{eq:u-core-positive}, we conclude
\begin{equation}
u_{\beta,a}(x)>0
\quad \text{for all } x\in\R. 
\label{eq:u-positive-final}
\end{equation}

For the fixed $a$, take $\beta_0(a)>0$ to be the minimum of the finitely many upper bounds on $\beta>0$ used in Steps 1--6. Equations \eqref{eq:u-positive-final} and \eqref{eq:v-positive-final}, together with the already established asymptotics and local convergence, prove Theorem~\ref{thm:mainsemi}.
\end{proof}

\noindent{\bf Acknowledgments.} This work was completed while H. Yang was visiting The Chinese University of Hong Kong. He would like to thank the Department of Mathematics and the Institute of Mathematical Sciences for their hospitality. The research of Z. Chen is supported by National Key \text{R\&D} Program of China (Grant 2023YFA1010002) and NSFC (No. 12222109). The research of J. Wei was supported by National Key R\&D Program of China (Grant No. 2022YFA1005602) and Hong Kong General Research Fund (No. 14303125) ``On Fujita equation in the critical or supercritical regime''. The research of H. Yang is supported by NSFC (No. 12671139 and No. 12301140). The authors used AI-assisted tools, principally ChatGPT/Codex, for brainstorming and manuscript editing. AI output was not treated as a mathematical authority. The authors independently worked and verified all theorem statements, proofs, calculations, constants, citations, and final prose, and take full responsibility for the contents of the paper.

\bigskip 
\newpage

\noindent Zhijie Chen 

\noindent Department of Mathematical Sciences, Yau Mathematical Sciences Center \\
Tsinghua University, Beijing 100084, China \\[1mm]
Email: \textsf{zjchen2016@tsinghua.edu.cn}  

\bigskip 

\noindent Juncheng Wei 

\noindent Department of Mathematics \\ 
The Chinese University of Hong Kong, Shatin, N.T., Hong Kong \\[1mm] 
Email: \textsf{wei@math.cuhk.edu.hk}

\bigskip 

\noindent Hui Yang

\noindent School of Mathematical Sciences \\
Shanghai Jiao Tong University, Shanghai 200240, China \\[1mm]
Email: \textsf{hui-yang@sjtu.edu.cn}

\end{document}